\documentclass[11pt,a4paper]{amsart}

\usepackage[T1]{fontenc}
\usepackage[utf8]{inputenc}
\usepackage{amsmath,amssymb,amsthm}
\usepackage{amscd}
\usepackage{enumitem}
\usepackage[hidelinks]{hyperref}
\makeatletter
\@ifundefined{subjclassname@2020}{%
  \@namedef{subjclassname@2020}{\textup{2020} Mathematics Subject Classification}}{}
\makeatother

\theoremstyle{plain}
\newtheorem{theorem}{Theorem}[section]
\newtheorem{proposition}[theorem]{Proposition}
\newtheorem{lemma}[theorem]{Lemma}
\newtheorem{corollary}[theorem]{Corollary}
\newtheorem{question}[theorem]{Question}
\theoremstyle{definition}

\theoremstyle{remark}
\newtheorem{remark}[theorem]{Remark}

\newcommand{\C}{\mathbb{C}}
\newcommand{\Q}{\mathbb{Q}}
\newcommand{\Z}{\mathbb{Z}}
\renewcommand{\P}{\mathbb{P}}
\newcommand{\A}{\mathbb{A}}
\newcommand{\OO}{\mathcal{O}}
\newcommand{\J}{\mathcal{J}}
\newcommand{\fm}{\mathfrak{m}}
\newcommand{\red}{\mathrm{red}}
\newcommand{\reg}{\mathrm{reg}}
\newcommand{\Id}{\mathrm{Id}}
\newcommand{\tX}{\widetilde X}
\newcommand{\tp}{\tilde p}
\DeclareMathOperator{\Sing}{Sing}
\DeclareMathOperator{\Spec}{Spec}
\DeclareMathOperator{\codim}{codim}
\DeclareMathOperator{\age}{age}

\begin{document}

\title{On flatness of conic fibrations over singular bases}

\author{Eleonora A. Romano}
\address{Universit\`a di Genova, Dipartimento di Matematica, Dipartimento di eccellenza 2023--2027, Via Dodecaneso 35, 16146 Genova, Italy}
\email{eleonoraanna.romano@unige.it}


\begin{abstract}
Let $p\colon X\to Y$ be a $K_X$-negative fiber type contraction with one-dimensional fibers from a klt variety. If $Y$ is smooth, then $p$ is flat by Miracle Flatness. In general, we observe that the non-flat locus is contained in the singular locus of $Y$, and that it coincides with it when $X$ has isolated singularities. We also show that every fiber of $p$ has anticanonical degree at least $2$, and that $p$ is flat exactly over the points whose fiber has anticanonical degree $2$. We construct non-flat examples over singular bases, and we compute the multiplicity of their non-reduced fibers. We deduce that the flatness statement in Cutkosky's theorem on contractions from Gorenstein terminal $\Q$-factorial threefolds does not extend to $\Q$-factorial varieties of higher dimension. The factorial case in higher dimension remains open.
\end{abstract}

\maketitle

\section{Introduction}\label{sec:intro}

In the framework of the Minimal Model Program (MMP), $K_X$-negative fiber type contractions $p\colon X\to Y$ play a fundamental role. When $X$ is a complex smooth projective variety and every fiber of $p$ is one-dimensional, then $Y$ is smooth and $p$ is a conic bundle; this goes back to Ando \cite[Theorem~3.1(ii)]{Ando}, see also \cite[Theorem~1.1]{RomanoFlat}. In this smooth context, $p$ is flat, and this property guarantees that every fiber of $p$ is isomorphic to a plane conic, see \cite[Theorem~1.2]{RomanoFlat}. When $X$ is moreover Fano, much more is known about the structure of $p$; for instance, the relative Picard number is at most $8$ \cite[Theorem~1.1]{RomanoNonEl}. It is therefore natural to ask what happens when $X$ is allowed to have mild singularities, and the first question concerns the flatness of the contraction.

In this paper we focus on \textit{conic fibrations} on projective varieties, that is, $K_X$-negative fiber type contractions on varieties with klt singularities, having one-dimensional fibers. Contractions of this kind from mildly singular Fano varieties were considered in \cite[Section~4]{DellaNoce}, under the name of \textit{generalized conic bundles}, and in \cite[Theorem~1.3]{RomanoNonEl}. We call them conic fibrations; the term conic bundle is reserved for the classical notion, that is, for a flat family of plane conics. In dimension $3$, when $X$ is terminal, these are the $\Q$-conic bundles in the sense of Mori and Prokhorov \cite[Definition~1.1]{MP}.

\medskip
\noindent\textbf{Flatness of conic fibrations.} We first describe the non-flat locus of a conic fibration $p\colon X\to Y$, and we give a flatness criterion in terms of the anticanonical degree of the fibers. For a point $y\in Y$ we denote by $Z_y:=p^{-1}(y)$ the scheme-theoretic
fiber of $p$ over $y$, and by $[Z_y]=\sum_i e_iC_i$ its fundamental
cycle, where the $C_i$ are the irreducible components of $Z_y$ and the
$e_i$ their multiplicities (see Section~\ref{sec:conventions}).

\begin{theorem}\label{thm:main}
Let $X$ be a complex, normal, projective variety with klt singularities, and let $p\colon X\to Y$ be a conic fibration. Then:
\begin{enumerate}[label=\textup{(\alph*)}]
\item the non-flat locus $W$ is closed in $Y$, and
\[
\Sing(Y)\cap p(X_\reg)\subseteq W\subseteq\Sing(Y);
\]
in particular $\codim_Y(W)\ge2$;
\item for every point $y\in Y$ we have $-K_X\cdot[Z_y]\ge2$, and equality holds if and only if $y\notin W$; in particular, $p$ is flat if and only if $-K_X\cdot[Z_y]=2$ for every point $y\in Y$.
\end{enumerate}
\end{theorem}

Since a point $y\in Y$ belongs to $p(X_\reg)$ if and only if the fiber $Z_y$ is not contained in $\Sing(X)$, part (a) has the following immediate consequence.

\begin{corollary}\label{cor:nonflat}
In the setting of Theorem~\ref{thm:main}, assume that no fiber of $p$ over a singular point of $Y$ is contained in $\Sing(X)$; this holds, for instance, if $X$ has isolated singularities. Then $W=\Sing(Y)$; in particular, $p$ is flat if and only if $Y$ is smooth.
\end{corollary}

In \cite[Section~4]{DellaNoce} it is remarked that, unlike smooth conic bundles, the fibers of these contractions are allowed to have embedded points or, equivalently, the contraction is not necessarily flat. Our results make this remark precise: the fibers never have embedded points (Lemma~\ref{lem:fibers}(iii)), while non-flat contractions of this kind do exist, even when $X$ is Gorenstein (Proposition~\ref{prop:examples}).

When $X$ is Gorenstein, part (a) also allows us to extend \cite[Proposition~1.3]{RomanoFlat}, where the target is assumed to be smooth, to the whole flat locus of $p$.

\begin{corollary}\label{cor:conics}
In the setting of Theorem~\ref{thm:main}, assume that $X$ is Gorenstein. Then $p_*\OO_X(-K_X)$ is locally free of rank $3$ over $Y\setminus W$, $p^{-1}(Y\setminus W)$ embeds over $Y\setminus W$ into $\P\bigl(p_*\OO_X(-K_X)|_{Y\setminus W}\bigr)$, and through this embedding every fiber of $p$ over $Y\setminus W$ is a plane conic.
\end{corollary}

If every fiber of $p$ is reduced, then $p$ is flat. This is a consequence of classical results of Grothendieck (Proposition~\ref{prop:reduced-flat}). In particular, a non-flat $p$ has a non-reduced fiber, and in our examples this fiber has anticanonical degree strictly larger than $2$ (Proposition~\ref{prop:fiber}). We introduce two conditions on $p$:
\begin{itemize}
\item[\textup{(H1)}] $-K_X\cdot[Z_y]=2$ for every point $y\in Y$;
\item[\textup{(H2)}] $Z_y=(Z_y)_\red$ for every point $y\in Y$.
\end{itemize}
By Theorem~\ref{thm:main}(b), $p$ is flat if and only if \textup{(H1)} holds. By Proposition~\ref{prop:reduced-flat}, \textup{(H2)} implies that $p$ is flat, hence it implies \textup{(H1)}; the converse does not hold (Remark~\ref{rem:H2H1}).

We point out that flatness criteria in terms of the singularities of the fibers go back to Hironaka, and have been generalized by Koll\'ar, in particular to normal bases (see \cite{KollarFlat} and the references given there). As observed in \cite[p.~715]{KollarFlat}, the dimension and the degree of the fibers characterize flatness only in special cases, such as families of hypersurfaces; by Theorem~\ref{thm:main}(b), conic fibrations are one of these cases.

\medskip
\noindent\textbf{Cutkosky's theorem in higher dimension.} Notice that when the target $Y$ is smooth, the flatness of $p$ follows from Miracle Flatness \cite[Theorem~23.1]{Matsumura}, since $X$ is Cohen--Macaulay and all the fibers have dimension $\dim X-\dim Y$. In general, however, $Y$ can be singular, and Miracle Flatness no longer applies. In dimension $3$ this does not happen when $X$ is Gorenstein, terminal and $\Q$-factorial and $p$ is elementary, by the following theorem of Cutkosky (see also \cite[Corollary~2.4.2]{MP} for $\Q$-conic bundles in general).

\begin{theorem}[Cutkosky {\cite[Theorem~7]{Cutkosky}}]\label{thm:Cutkosky}
Let $X$ be a projective, normal, Gorenstein, terminal, $\Q$-factorial threefold, and let $p\colon X\to Y$ be an elementary $K_X$-negative contraction of fiber type with $\dim Y=2$. Then $Y$ is smooth and $p$ is flat; in particular $p$ is a conic bundle.
\end{theorem}

For Gorenstein terminal threefolds, $\Q$-factoriality is equivalent to factoriality \cite[Lemma~2]{Cutkosky}, so Theorem~\ref{thm:Cutkosky} could equally be stated for factorial $X$. In higher dimension the two notions differ. At least locally, the terminality assumption in Theorem~\ref{thm:Cutkosky} cannot be replaced by canonicity (Remark~\ref{rem:HJL}).

The second aim of this paper is to show that Theorem~\ref{thm:Cutkosky} does not extend to higher dimensions. Note first that in higher dimension the base can be singular even if $X$ is factorial and $p$ is flat (Remark~\ref{rem:nonflat-locus}). So the relevant part of Theorem~\ref{thm:Cutkosky} is the flatness of $p$, and we show that it fails for $\Q$-factorial varieties. To this end we prove the following result.

\begin{proposition}\label{prop:examples}
For every integer $n\ge3$ there exists an elementary $K_X$-negative fiber type contraction $p\colon X\to Y$ with one-dimensional fibers, from an $n$-dimensional terminal $\Q$-factorial Fano variety $X$ onto a singular base $Y$, such that $p$ is not flat. More precisely:
\begin{enumerate}[label=\textup{(\alph*)}]
\item $X$ has $2^n$ isolated singular points; $X$ is Gorenstein if $n$ is even, and has index $2$ if $n$ is odd;
\item $Y$ has $2^{n-1}$ isolated singular points; they are $A_1$ surface singularities if $n=3$, and $Y$ is terminal if $n\ge4$;
\item $X$ is $\Q$-factorial but not factorial;
\item $p$ is flat exactly over $Y_\reg$; the fiber $Z_{y_0}$ over each singular point $y_0$ of $Y$ is Cohen--Macaulay, non-reduced, and satisfies $-K_X\cdot[Z_{y_0}]=n$; in particular the conditions \textup{(H1)} and \textup{(H2)} above fail simultaneously.
\end{enumerate}
\end{proposition}

These examples are quotients of a product of projective lines by an involution. The case $n=3$ is not new: over a neighborhood of a singular point of $Y$ the contraction is a toroidal $\Q$-conic bundle of Mori and Prokhorov \cite[(1.1.1)]{MP} (see Remark~\ref{rem:toroidal}). Finally, taking products with copies of $\P^1$ we obtain examples of the same kind in every dimension $N\ge4$, so the flatness statement of Theorem~\ref{thm:Cutkosky} fails for $\Q$-factorial varieties in every dimension $N\ge4$. More precisely, we get the following:

\begin{corollary}\label{cor:allN}
For every integer $N\ge4$ there exists an elementary $K_{X_N}$-negative contraction $p_N\colon X_N\to Y_N$ with one-dimensional fibers, from a projective, normal, Gorenstein, terminal, $\Q$-factorial variety $X_N$ of dimension $N$ onto a singular variety $Y_N$, such that $p_N$ is not flat.
\end{corollary}

All these examples are $\Q$-factorial but not factorial, and this is forced by the base, which is not factorial: if $X$ is factorial, then so is $Y$ (Lemma~\ref{lem:factorial-base}). Whether the flatness statement of Theorem~\ref{thm:Cutkosky} holds for factorial varieties of dimension $\ge4$ remains open (Question~\ref{q:factorial}).

\medskip
\noindent\textbf{Outline of the paper.} Section~\ref{sec:conventions} fixes notation and conventions. Theorem~\ref{thm:main} and Corollaries~\ref{cor:nonflat} and~\ref{cor:conics} are proved in Section~\ref{sec:flatness}. Section~\ref{sec:prelim} collects the tools on quotient singularities that we need. Section~\ref{sec:examples} constructs the examples and proves Proposition~\ref{prop:examples}, except for the description of the fibers in part (d), and Corollary~\ref{cor:allN}. Finally, Section~\ref{sec:fibers} computes the fibers over the singular points of the base, which completes the proof of Proposition~\ref{prop:examples}(d), and discusses the factorial case (Subsection~\ref{sec:questions}).

\section{Conventions and notation}\label{sec:conventions}

We work over $\C$. A \emph{variety} is an integral separated scheme of finite type over $\C$. By a point we mean a closed point, unless otherwise stated, and the fibers of a morphism are considered with their scheme structure. Recall that a morphism of varieties is flat as soon as it is flat at every closed point, because the set of points at which it is flat is open \cite[Theorem~24.3]{Matsumura}.

\medskip
\noindent\textbf{Singularities.} For the definition of discrepancy and of canonical, terminal and klt singularities we refer to \cite[Definition~2.34]{KM}. A normal variety is \emph{$\Q$-factorial} if every Weil divisor is $\Q$-Cartier, and \emph{locally factorial} (or simply \emph{factorial}) if every Weil divisor is Cartier. A normal variety $X$ is \emph{Gorenstein} if it is Cohen--Macaulay and $K_X$ is Cartier; the \emph{index} of $X$ is the smallest integer $r\ge1$ such that $rK_X$ is Cartier. A variety with klt singularities has rational singularities \cite[Theorem~5.22]{KM}, hence it is Cohen--Macaulay \cite[Theorem~5.10]{KM}. We denote by $\Sing(X)$ the singular locus of a variety $X$, which is a closed subset, and we put $X_\reg:=X\setminus\Sing(X)$.

\medskip
\noindent\textbf{Picard numbers.} For a projective variety $X$ we denote by $N^1(X)$ the real vector space of Cartier divisors up to numerical equivalence, by $N_1(X)$ the real vector space of $1$-cycles up to numerical equivalence (the two are dual to each other), and by $\rho_X:=\dim N^1(X)$ the Picard number. If $p\colon X\to Y$ is a surjective morphism, then $p^*\colon N^1(Y)\to N^1(X)$ is injective and its image is orthogonal to the subspace $N_1(X/Y)\subset N_1(X)$ spanned by the classes of the curves contracted by $p$; hence $\dim N_1(X/Y)\le\rho_X-\rho_Y$. 

\medskip
\noindent\textbf{Contractions and fibers.} A \emph{contraction} $p\colon X\to Y$ of normal, projective varieties is a surjective morphism with connected fibers; it is of \emph{fiber type} if $\dim Y<\dim X$. It is \emph{$K_X$-negative} if $K_X$ is $\Q$-Cartier and $-K_X$ is $p$-ample, and \emph{elementary} if $\rho_X-\rho_Y=1$. A \emph{conic fibration} is a $K_X$-negative contraction of fiber type $p\colon X\to Y$ from a normal projective variety with klt singularities, whose fibers are one-dimensional. Every irreducible component of a fiber of $p$ has dimension at least $\dim X-\dim Y=1$ \cite[II, Ex.~3.22(b)]{Hartshorne}, so the fibers of a conic fibration have pure dimension one.
For a point $y\in Y$ we denote by $Z_y:=p^{-1}(y)$ the scheme-theoretic fiber. For a closed subscheme $Z'\subseteq X$ of dimension at most one, for instance a fiber $Z_y$ with $\dim Z_y=1$, let $C_1,\dots,C_r$ be the one-dimensional irreducible components of $Z'$, let $\eta_i$ be the generic point of $C_i$ and let $e_i:=\operatorname{length}\OO_{Z',\eta_i}\ge1$; the fundamental cycle of $Z'$ is $[Z']:=\sum_i e_iC_i$ and, for a $\Q$-Cartier divisor $D$, we put $D\cdot[Z']:=\sum_i e_i\,(D\cdot C_i)$. The \emph{non-flat locus} $W\subset Y$ is the set of points $y\in Y$ such that $p$ is not flat at some point of $p^{-1}(y)$; it is a closed subset of $Y$ (Lemma~\ref{lem:nonflat-sing}).

\medskip
\noindent\textbf{Embedded points.} For a point $y\in Y$ we say that $Z_y$ has \emph{embedded points} if $\OO_{Z_y}$ has a non-zero subsheaf supported on a finite set. If $Z_y$ has pure dimension one, this means that $Z_y$ has an embedded associated point, and it happens if and only if $Z_y$ is not Cohen--Macaulay.

\section{Flatness of conic fibrations}\label{sec:flatness}

In this section we prove Theorem~\ref{thm:main} and Corollaries~\ref{cor:nonflat} and~\ref{cor:conics}. Let us keep the notation introduced in that theorem.

\subsection{Pointwise vanishing of \texorpdfstring{$H^1$}{H1} on the fibers}

In this subsection we recall a vanishing statement on every scheme-theoretic fiber, and we deduce that every fiber of $p$ has only constant global functions and no embedded points. The vanishing is known: in dimension $3$ it is classical \cite[(1.2)--(1.3)]{Mori88}, \cite[Theorem~1.1 and Corollary~1.1.1]{Pro97}, and in general it can be found in \cite[Proposition~1.7]{AWview} and in the references given there. When $p$ is flat, the absence of embedded points in the fibers goes back to \cite[Lemma~(3.25)]{Mori82}; but here we do not assume that $p$ is flat.

\begin{lemma}\label{lem:fibers}
Let $m\ge0$ be an integer and put $M:=\OO_X(-mK_X)$.
\begin{enumerate}[label=\textup{(\roman*)}]
\item $R^ip_*M=0$ for every $i>0$; in particular $Rp_*\OO_X=\OO_Y$.
\item Assume that $mK_X$ is Cartier. Then for every point $y\in Y$ and every closed subscheme $Z'\subseteq X$ whose support is contained in $Z_y$, we have $H^1(Z',M\otimes\OO_{Z'})=0$. In particular $H^1(Z',\OO_{Z'})=0$ and $h^0(Z',\OO_{Z'})=\chi(\OO_{Z'})$.
\item For every point $y\in Y$ we have $H^0(Z_y,\OO_{Z_y})=\C$; in particular $\chi(\OO_{Z_y})=1$. Moreover $Z_y$ has no embedded points, that is, $Z_y$ is Cohen--Macaulay.
\end{enumerate}
\end{lemma}

\begin{proof}
(i) The divisor $D:=-mK_X$ is $\Q$-Cartier and $D-K_X$ is $p$-ample. As $X$ is klt, the relative Kawamata--Viehweg vanishing theorem (see \cite[Theorem~1-2-5 and Remark~1-2-6]{KMM}) gives $R^ip_*M=0$ for all $i>0$. Moreover $p_*\OO_X=\OO_Y$ because $p$ is a contraction.

(ii) This is \cite[Proposition~1.7]{AWview}. In the notation of \emph{loc.\ cit.}, if $m>0$ we take $L:=\OO_X(-mK_X)$, $r:=1/m$ and $t:=1$; if $m=0$ we take $L:=\OO_X(-m'K_X)$, with $m'\ge1$ such that $m'K_X$ is Cartier, $r:=1/m'$ and $t:=0$. In both cases $K_X+rL$ is trivial and $t>-r$. Finally, $h^0(Z',\OO_{Z'})=\chi(\OO_{Z'})$ because $Z'$ has dimension at most one.

(iii) Let $Z:=Z_y$, with ideal sheaf $\J=\fm_y\OO_X$, and let $U\subseteq Y$ be an affine open neighborhood of $y$, and let $\fm\subset\OO_Y(U)$ be the maximal ideal of $y$. Let $f_1,\dots,f_d$ be generators of $\fm$. Over $U$, the ideal sheaf $\J$ is the image of the morphism $\OO_X^{\oplus d}\to\OO_X$ defined by $f_1,\dots,f_d$; let $\mathcal K$ be the kernel of the surjection $\OO_X^{\oplus d}\to\J$. Since the fibers of $p$ have dimension one, $R^2p_*\mathcal K=0$ \cite[Corollary~III.11.2]{Hartshorne}; hence $R^1p_*\J$ is a quotient of $(R^1p_*\OO_X)^{\oplus d}$, which vanishes by (i). As $U$ is affine, we get $H^1(p^{-1}(U),\J)=0$, and the exact sequence $0\to\J\to\OO_X\to\OO_Z\to0$ shows that the restriction map
\[
\OO_Y(U)=H^0\bigl(p^{-1}(U),\OO_X\bigr)\longrightarrow H^0(Z,\OO_Z)
\]
is surjective. This map vanishes on $\fm$, so $H^0(Z,\OO_Z)$ is a quotient of $\OO_Y(U)/\fm=\C$; since $Z$ is not empty, we conclude that $H^0(Z,\OO_Z)=\C$, and $\chi(\OO_Z)=1$ by (ii).

Finally, let $\mathcal T\subseteq\OO_Z$ be a subsheaf supported on a finite set. A non-zero global section of $\mathcal T$ would be a non-zero element of $H^0(Z,\OO_Z)=\C$, that is, a non-zero constant $c$; but then $c$ would be a unit of $\OO_{Z,z}$ lying in $\mathcal T_z$ for every $z\in Z$, which is impossible because $\mathcal T_z=0$ for all but finitely many points $z$ of the one-dimensional scheme $Z$. Hence $H^0(Z,\mathcal T)=0$, and so $\mathcal T=0$, because $\mathcal T$ is supported on a finite set. Thus $Z$ has no embedded points; since it has pure dimension one, it is Cohen--Macaulay (see Section~\ref{sec:conventions}).
\end{proof}

\subsection{The non-flat locus} The results in this subsection allow us to deduce Theorem~\ref{thm:main}(a) and Corollary~\ref{cor:nonflat}.

\begin{lemma}\label{lem:nonflat-sing}
The non-flat locus $W$ is closed in $Y$, and $\Sing(Y)\cap p(X_\reg)\subseteq W\subseteq\Sing(Y)$; in particular $\codim_Y(W)\ge2$.
\end{lemma}

\begin{proof}
The set $F\subset X$ of points at which $p$ is flat is open, and $W=p(X\setminus F)$. Since $p$ is proper, $W$ is closed.

Let $y\in Y$ be a smooth point and let $x\in Z_y$. As observed in Section~\ref{sec:conventions}, the fiber $Z_y$ has pure dimension one, so we have $\dim\OO_{Z_y,x}=1$ and $\dim\OO_{X,x}=\dim\OO_{Y,y}+\dim\OO_{Z_y,x}$. Since $\OO_{Y,y}$ is regular and $\OO_{X,x}$ is Cohen--Macaulay, $p$ is flat at $x$ by Miracle Flatness \cite[Theorem~23.1]{Matsumura}. Hence $y\notin W$, and this proves $W\subseteq\Sing(Y)$.

Now let $y\in\Sing(Y)$ and let $x\in p^{-1}(y)$ be a smooth point of $X$. Then $\OO_{X,x}$ is regular and $\OO_{Y,y}$ is not, so $p$ is not flat at $x$ by the descent of regularity under flat local homomorphisms \cite[Theorem~23.7]{Matsumura}; hence $y\in W$.

Finally, since $Y$ is regular in codimension one, we get $\codim_Y\Sing(Y)\ge2$, and hence $\codim_Y(W)\ge2$.
\end{proof}

\begin{proof}[Proof of Corollary~\ref{cor:nonflat}]
By Lemma~\ref{lem:nonflat-sing}, $W\subseteq\Sing(Y)$. Conversely, let $y\in\Sing(Y)$. By assumption $Z_y\not\subset\Sing(X)$, so $y\in p(X_\reg)$, and hence $y\in W$ by Lemma~\ref{lem:nonflat-sing}. Thus $W=\Sing(Y)$. If $X$ has isolated singularities, the assumption holds because $\Sing(X)$ is finite, while the fibers of $p$ are one-dimensional. Finally, $p$ is flat if and only if $W=\varnothing$, that is, if and only if $Y$ is smooth.
\end{proof}

\begin{remark}\label{rem:nonflat-locus}
The proofs of Lemma~\ref{lem:nonflat-sing} and of Corollary~\ref{cor:nonflat} are local on $Y$, so they apply to algebraic germs of conic fibrations as well. For instance, a terminal threefold has isolated singularities, so for a $\Q$-conic bundle in the sense of \cite{MP} the non-flat locus is exactly the set of singular points of the base surface. On the other hand, both inclusions in Lemma~\ref{lem:nonflat-sing} can be strict. If $Y$ is a projective hypersurface of dimension $\ge4$ with a single ordinary double point, then $Y$ is Gorenstein and terminal, and it is factorial by \cite[Exp.~XI, Cor.~3.14]{SGA2}; hence so is $X:=Y\times\P^1$, and the projection $X\to Y$ is a flat elementary $K_X$-negative contraction onto a singular base. In this case we have $W=\varnothing\ne\Sing(Y)$, and indeed the fiber over the singular point of $Y$ is contained in $\Sing(X)$. In the example of Han, Jiang and Luo (Remark~\ref{rem:HJL}), instead, the whole fiber over the singular point $o$ of the base is contained in $\Sing(X)$, so that $o\notin p(X_\reg)$, but $o\in W$.
\end{remark}

\subsection{Numerical constraints and classification of reduced fibers}

\begin{remark}\label{rem:general-fiber}
By generic smoothness, the general fiber $F$ of $p$ is a smooth curve lying in the smooth locus of $X$. The normal bundle of $F$ is trivial, so by adjunction $K_F=K_X|_F$, and $\deg K_F=K_X\cdot F<0$ because $-K_X$ is $p$-ample. Hence $F\cong\P^1$ and $-K_X\cdot F=2$.
\end{remark}

For conic bundles on smooth threefolds the following description of the fibers is due to Mori \cite[Lemma~(3.25)]{Mori82}. Using the results of \cite{AWview} recalled above, his argument applies in our setting; we include it for the reader's convenience.

\begin{proposition}\label{prop:reduced-fibers}
Assume that $X$ is Gorenstein, and let $y\in Y$ be a point with $-K_X\cdot[Z_y]=2$. Then the reduced fiber $(Z_y)_\red$ is either an irreducible curve isomorphic to $\P^1$, or the union of two smooth rational curves $C_1,C_2$ meeting transversally at a single point, with $-K_X\cdot C_1=-K_X\cdot C_2=1$.
\end{proposition}

\begin{proof}
Write $[Z_y]=\sum_{i=1}^re_iC_i$ with $e_i\ge1$. Since $K_X$ is Cartier and $-K_X$ is $p$-ample, the numbers $-K_X\cdot C_i$ are positive integers, so that
\[
r\le\sum_{i=1}^re_i(-K_X\cdot C_i)=-K_X\cdot[Z_y]=2.
\]
By \cite[Corollary~1.9]{AWview}, every $C_i$ is a smooth rational curve. If $r=2$, then $e_1=e_2=1$ and $-K_X\cdot C_1=-K_X\cdot C_2=1$. Moreover $(Z_y)_\red=C_1\cup C_2$ is connected and reduced, and $H^1(\OO_{C_1\cup C_2})=0$ by Lemma~\ref{lem:fibers}(ii), so that $\chi(\OO_{C_1\cup C_2})=1$. Then the exact sequence
\[
0\longrightarrow\OO_{C_1\cup C_2}\longrightarrow\OO_{C_1}\oplus\OO_{C_2}\longrightarrow\OO_{C_1\cap C_2}\longrightarrow0,
\]
where $C_1\cap C_2$ is the scheme-theoretic intersection, gives $h^0(\OO_{C_1\cap C_2})=1+1-1=1$. Hence $C_1$ and $C_2$ meet transversally at a single point.
\end{proof}

\begin{remark}\label{rem:H2H1}
If $X$ is Gorenstein, Proposition~\ref{prop:reduced-fibers} shows that over $Y\setminus W$ the reduced fiber $(Z_y)_\red$ has one of two shapes. If $r=1$ in the proof above, then $-K_X\cdot C_1\in\{1,2\}$. The value $1$ forces $e_1=2$, so $Z_y$ carries a double structure on $(Z_y)_\red\cong\P^1$, as in a flat family of conics degenerating to a double line. In particular \textup{(H2)} is not necessary for flatness: indeed, there exist conic bundles $p\colon X\to Y$ with $X$ a smooth Fano variety having non-reduced fibers \textup{(}see for instance \cite[Remark~3.3]{RomPos}\textup{)}.
\end{remark}

\subsection{Flatness criteria}

\begin{proposition}[Grothendieck]\label{prop:reduced-flat}
Let $f\colon X\to Y$ be a surjective proper morphism from a variety $X$ onto a normal variety $Y$, all of whose fibers have dimension one. If every fiber of $f$ is reduced, then $f$ is flat.
\end{proposition}

Indeed, since $Y$ is normal and $f$ is equidimensional, $f$ is universally open by Chevalley's criterion \cite[IV, 14.4.4]{EGA4}, and a universally open morphism with geometrically reduced fibers over a reduced base is flat \cite[IV, 15.2.3]{EGA4}. The fibers over the non-closed points are geometrically reduced as well, since the set of points with this property is constructible \cite[IV, 9.7.7]{EGA4} and contains all the closed points.

The remaining part of this subsection is based on Hilbert polynomials. We prove the constancy of the degree of the fibers over the flat locus (Lemma~\ref{lem:degconst}), and the characterization of the flat locus in terms of the anticanonical degree of the fibers (Proposition~\ref{prop:flatchar}).

\begin{remark}\label{rem:linearization}
Since $-K_X$ is $p$-ample and $\Q$-Cartier, there exists $m_0\gg0$ such that $m_0K_X$ is Cartier and $L:=\OO_X(-m_0K_X)$ is $p$-very ample; fix such an $m_0$ once and for all. Flatness is local on $Y$, so we may replace $Y$ by an affine open subset $U$. Then $p_*L|_U$ is generated by finitely many sections, which gives a closed immersion $p^{-1}(U)\hookrightarrow\P^r_U$ over $U$, with $\OO(1)$ restricting to $L$.
\end{remark}

\begin{theorem}\textup{\cite[Ch.~III, Thm.~9.9]{Hartshorne}}\label{thm:hilbert}
Let $T$ be an integral Noetherian scheme, and let $X\subset\P^r_T$ be a closed subscheme, with $\OO_X(1)$ the restriction of the hyperplane bundle. For each point $t\in T$, not necessarily closed, let $P_t\in\Q[k]$ be the Hilbert polynomial of the fiber $X_t\subset\P^r_{k(t)}$ with respect to $\OO_X(1)|_{X_t}$, i.e.\ $P_t(k)=\chi(X_t,\OO_X(k)|_{X_t})$. Then $X\to T$ is flat if and only if $P_t$ is independent of $t\in T$.
\end{theorem}

In Theorem~\ref{thm:hilbert} the point $t$ runs over all the points of the scheme $T$, and each of them is the generic point of an irreducible closed subset $V\subseteq T$, namely its closure. When $T$ is of finite type over $\C$, the polynomial $P_t$ can be computed at closed points. Indeed, endow $V$ with its reduced structure; by generic flatness \cite[Theorem~24.1]{Matsumura} there is a non-empty open subset $V'\subseteq V$ over which $X\times_TV\to V$ is flat, and Theorem~\ref{thm:hilbert}, applied to $V'$, gives $P_t=P_s$ for every closed point $s$ of $T$ contained in $V'$.

\begin{lemma}\label{lem:hilbfiber}
Let $m\ge1$ be an integer such that $mK_X$ is Cartier, and put $L:=\OO_X(-mK_X)$. For every closed subscheme $Z'\subseteq X$ of dimension at most one, and every integer $k$,
\[
\chi\bigl(Z',L^{\otimes k}|_{Z'}\bigr)=m\bigl(-K_X\cdot[Z']\bigr)\cdot k+\chi(\OO_{Z'}).
\]
\end{lemma}

\begin{proof}
By the Riemann--Roch formula on the projective scheme $Z'$, which has dimension at most one, for every line bundle $M$ on $Z'$ we have $\chi(Z',M)=\deg M+\chi(\OO_{Z'})$, where $\deg M=\sum_ie_i\deg(M|_{C_i})$ (see \cite[Ch.~I, \S\S1--2]{Kleiman}). Taking $M=L^{\otimes k}|_{Z'}$ we get $\deg(M|_{C_i})=km(-K_X\cdot C_i)$, hence our claim.
\end{proof}

\begin{lemma}\label{lem:degconst}
Let $U\subseteq Y$ be a non-empty connected open subset over which $p$ is flat. Then $-K_X\cdot[Z_y]=2$ and $\chi(Z_y,\OO_{Z_y})=1$ for every point $y\in U$.
\end{lemma}

\begin{proof}
Fix the line bundle $L=\OO_X(-m_0K_X)$ of Remark~\ref{rem:linearization}. Let $U'\subseteq U$ be an affine open subset. It is an integral Noetherian scheme because $Y$ is a normal variety, and by Remark~\ref{rem:linearization} there is a closed immersion $p^{-1}(U')\hookrightarrow\P^r_{U'}$ over $U'$, with $\OO(1)$ restricting to $L$. Since $p$ is flat over $U'$, Theorem~\ref{thm:hilbert} shows that $y\mapsto\chi(Z_y,L^{\otimes k}|_{Z_y})$ is constant on $U'$, for every fixed $k\ge0$. Hence this function is locally constant on $U$, and therefore constant because $U$ is connected. For $k=0$ this is the constancy of $\chi(Z_y,\OO_{Z_y})$. For $k=1$, using Lemma~\ref{lem:hilbfiber}, we deduce that $-K_X\cdot[Z_y]$ is constant on $U$. Finally, for a general point $y\in U$ the fiber $Z_y$ is the general fiber $F\cong\P^1$ by Remark~\ref{rem:general-fiber}, so that $-K_X\cdot[Z_y]=2$ and $\chi(\OO_{Z_y})=1$.
\end{proof}

The following lemma compares a fiber with the flat limits of the nearby fibers, as in \cite[13.1]{KollarFlat}.

\begin{lemma}\label{lem:flatlimit}
Let $V\subseteq Y$ be an irreducible closed subset, with its reduced structure, and let $V'\subseteq V$ be a non-empty open subset such that $X\times_YV\to V$ is flat over $V'$. Let $y\in V$ and $y'\in V'$ be points. Then
\[
-K_X\cdot[Z_{y'}]\le-K_X\cdot[Z_y].
\]
\end{lemma}

\begin{proof}
We may assume that $y\ne y'$. Let $L=\OO_X(-m_0K_X)$ be as in Remark~\ref{rem:linearization}. Let us consider the limit of the fibers of $p$ along a curve through $y$ and $y'$ (see \cite[Ch.~III, Proposition~9.8]{Hartshorne}): we show that it is a closed subscheme of $Z_y$, with the same anticanonical degree as $Z_{y'}$. To this end, choose an irreducible curve $\Gamma\subseteq V$ containing $y$ and $y'$ \cite[\S6, Lemma]{Mumford}. Let $\nu\colon C\to\Gamma$ be the normalization, and choose points $c,c'\in C$ with $\nu(c)=y$ and $\nu(c')=y'$. Consider the projective morphism $X_C:=X\times_YC\to C$, let $\mathcal T\subseteq\OO_{X_C}$ be the ideal of the local sections annihilated by some non-zero local function on $C$, and let $X'\subseteq X_C$ be the closed subscheme defined by $\mathcal T$. The local rings of $C$ at its points are discrete valuation rings, and $\OO_{X'}$ is torsion-free over them, so $X'\to C$ is flat. Moreover, $X_C\to C$ is flat over $\nu^{-1}(V')$, so $\mathcal T$ vanishes there; in particular the fiber of $X'$ over $c'$ is $Z_{y'}$.

Since $X'\to C$ is flat and proper and $C$ is connected, as in the proof of Lemma~\ref{lem:degconst} we deduce that $\chi(X'_t,L^{\otimes k}|_{X'_t})$ does not depend on the point $t\in C$, for every $k$. Let $Z':=X'_c$: it is a closed subscheme of the fiber of $X_C$ over $c$, which is $Z_y$ because $k(c)=\C$. Comparing the values at $t=c$ and at $t=c'$, Lemma~\ref{lem:hilbfiber} gives $-K_X\cdot[Z']=-K_X\cdot[Z_{y'}]$. Since $\OO_{Z_y}\to\OO_{Z'}$ is surjective, the one-dimensional components of $Z'$ are components of $Z_y$, with smaller or equal multiplicities. Thus $[Z_y]-[Z']$ is an effective cycle supported on curves contracted by $p$, and its intersection with the $p$-ample divisor $-K_X$ is non-negative; hence $-K_X\cdot[Z']\le-K_X\cdot[Z_y]$.
\end{proof}

\begin{proposition}\label{prop:flatchar}
In the setting of Theorem~\ref{thm:main}, let $y\in Y$ be a point. Then $-K_X\cdot[Z_y]\ge2$, and equality holds if and only if $y\notin W$. In particular, $p$ is flat if and only if \textup{(H1)} holds.
\end{proposition}

\begin{proof}
The open subset $Y\setminus W$ of $Y$ is non-empty, by Lemma~\ref{lem:nonflat-sing}, and it is connected because $Y$ is irreducible; moreover $p$ is flat over it. Hence $-K_X\cdot[Z_{y'}]=2$ for every closed point $y'\in Y\setminus W$, by Lemma~\ref{lem:degconst}. Then Lemma~\ref{lem:flatlimit}, applied to $V=Y$ and $V'=Y\setminus W$, gives $-K_X\cdot[Z_y]\ge2$ for every closed point $y\in Y$.

Conversely, let $y\in Y$ be a closed point with $-K_X\cdot[Z_y]=2$, and let us show that $y\notin W$. Fix an affine open neighborhood $U\subseteq Y$ of $y$ and the closed immersion $p^{-1}(U)\hookrightarrow\P^r_U$ of Remark~\ref{rem:linearization}, where $L=\OO_X(-m_0K_X)$; for a point $t\in U$, not necessarily closed, we denote by $P_t$ the Hilbert polynomial of the fiber of $p$ over $t$, as in Theorem~\ref{thm:hilbert}. By Lemmas~\ref{lem:fibers} and~\ref{lem:hilbfiber}, for every closed point $s\in U$ we have
\[
P_s(k)=\chi\bigl(Z_s,L^{\otimes k}|_{Z_s}\bigr)=m_0\bigl(-K_X\cdot[Z_s]\bigr)k+1;
\]
in particular $P_y=P$, where $P(k):=2m_0k+1$.

Let $V\subseteq Y$ be an irreducible closed subset containing $y$, with its reduced structure, and let $t$ be its generic point, which belongs to $U$ because $y\in V\cap U$; we claim that $P_t=P$. As explained after Theorem~\ref{thm:hilbert}, there is a non-empty open subset $V'\subseteq V\cap U$ over which $X\times_YV\to V$ is flat, and $P_t=P_{y'}$ for every closed point $y'$ of $Y$ contained in $V'$. For such a point $y'$, Lemma~\ref{lem:flatlimit} gives $-K_X\cdot[Z_{y'}]\le-K_X\cdot[Z_y]=2$, and $-K_X\cdot[Z_{y'}]\ge2$ by the first part of the proof; hence $P_{y'}=P$, and therefore $P_t=P$.

Now $T:=\Spec\OO_{Y,y}$ is an integral Noetherian scheme, its points are exactly the generic points $t$ of the irreducible closed subsets $V$ considered above, and the fibers of $p^{-1}(U)\times_UT\to T$ are fibers of $p$. Thus Theorem~\ref{thm:hilbert} (the ``if'' part), applied to the closed subscheme $p^{-1}(U)\times_UT\subseteq\P^r_T$, shows that $p^{-1}(U)\times_UT\to T$ is flat. This means that $p$ is flat at every point of $Z_y$, that is, $y\notin W$.
\end{proof}

\begin{remark}
By Proposition~\ref{prop:flatchar}, the points of $W$ are exactly the points $y\in Y$ with $-K_X\cdot[Z_y]>2$; in the setting of Corollary~\ref{cor:nonflat}, these are the singular points of $Y$.
\end{remark}

\begin{proof}[Proof of Theorem~\ref{thm:main}]
We deduce (a) by Lemma~\ref{lem:nonflat-sing}, while (b) is Proposition~\ref{prop:flatchar}.
\end{proof}

\subsection{Conic bundle structure over the flat locus}

\begin{proof}[Proof of Corollary~\ref{cor:conics}]
Let $U:=Y\setminus W$. By Lemma~\ref{lem:nonflat-sing}, $U$ is a non-empty open subset of $Y$ containing $Y_\reg$, over which $p$ is flat. Put $X_U:=p^{-1}(U)$ and $\mathcal F:=\OO_X(-K_X)|_{X_U}$; it is an invertible sheaf because $X$ is Gorenstein.

For every point $y\in U$ we have $\chi(Z_y,\mathcal F^{\otimes k}|_{Z_y})=2k+1$ for every integer $k$, by Lemmas~\ref{lem:hilbfiber} and~\ref{lem:degconst} applied with $m=1$, and $H^1(Z_y,\mathcal F|_{Z_y})=0$ by Lemma~\ref{lem:fibers}(ii) with $m=1$. Exactly as in the proof of \cite[Proposition~1.3]{RomanoFlat}, we deduce that $\mathcal E:=p_*\mathcal F$ is locally free of rank $3$ on $U$ \cite[Theorem~III.12.11]{Hartshorne}, and that $\mathcal F$ is $p$-very ample over $U$ \cite[Corollary~1.11.1]{AWview}, so that $X_U$ embeds into $\P(\mathcal E)$ over $U$, with $\OO_{\P(\mathcal E)}(1)$ restricting to $\mathcal F$.
Finally, let $y\in U$ be a point. The image of $Z_y$ in $\P(\mathcal E\otimes k(y))\cong\P^2$ is a one-dimensional subscheme without embedded points, by Lemma~\ref{lem:fibers}(iii), and with Hilbert polynomial $2k+1$. Such a subscheme of $\P^2$ is an effective Cartier divisor of degree $2$, that is, a plane conic.
\end{proof}

\section{Preliminaries and invariant theory tools}\label{sec:prelim}
In this section, we recall some preliminary results from invariant theory that are needed to construct the examples of non-flat morphisms.

Let $G\subset GL(n,\C)$ be a finite group, acting on $\C^n$ by multiplication. A \emph{pseudoreflection} is an element $h\ne\Id$ of $G$ fixing a hyperplane pointwise.

\begin{theorem}[Reid--Tai criterion {\cite{Reid80,Tai}}; see also {\cite[(4.11)]{Reid87}}]\label{thm:ReidTai}
Let $G=\langle g\rangle\subset GL(n,\C)$ be cyclic of order $r$, with $g=\mathrm{diag}(\zeta^{a_1},\dots,\zeta^{a_n})$, $\zeta=e^{2\pi i/r}$ and $0\le a_j<r$, and assume that $G$ contains no pseudoreflections. For $k=1,\dots,r-1$ set
\[
\age(g^k):=\frac1r\sum_{j=1}^n\bigl(ka_j\bmod r\bigr).
\]
Then $\C^n/G$ is canonical if and only if $\age(g^k)\ge1$ for every $k$, and terminal if and only if $\age(g^k)>1$ for every $k$.
\end{theorem}

\begin{theorem}[Watanabe {\cite{Watanabe}}; see also {\cite[Chapter~4]{Benson}}]\label{thm:Watanabe}
Let $G\subset GL(n,\C)$ be a finite group.
\begin{enumerate}[label=\textup{(\arabic*)}]
\item If $G\subset SL(n,\C)$, then $\C[x_1,\dots,x_n]^G$ is Gorenstein \textup{\cite[Part~I]{Watanabe}}.
\item If $G$ contains no pseudoreflections, then $\C[x_1,\dots,x_n]^G$ is Gorenstein if and only if $G\subset SL(n,\C)$ \textup{\cite[Part~II]{Watanabe}}.
\end{enumerate}
\end{theorem}

We will use the following elementary fact on quotient maps, which easily follows by \cite[Exp.~V, Cor.~2.3--2.4]{SGA1}.

\begin{lemma}\label{lem:etale}
Let $V$ be a smooth quasi-projective variety and $G$ a finite group acting faithfully on $V$ by automorphisms, with quotient map $\pi\colon V\to V/G$. Let $\Sigma\subset V$ be the set of points fixed by some element $g\ne1$ of $G$; it is a closed subset. Then $\pi$ is \'etale on $V\setminus\Sigma$, that is, on the open subset where $G$ acts freely.
\end{lemma}

For $n\ge2$ let $Q_n:=\C^n/\{\pm\Id\}$, and denote by $0\in Q_n$ the image of the origin.

\begin{lemma}\label{lem:Qn}
Let $n\ge 2$. The singularity $Q_n$ is canonical, and it is terminal if and only if $n\ge 3$. Moreover $K_{Q_n}$ is Cartier if and only if $n$ is even; when $n$ is odd, $2K_{Q_n}$ is Cartier. Finally, the local ring $\mathcal O_{Q_n,0}$ is not regular.
\end{lemma}

\begin{proof}
The group $\{\pm\Id_n\}$ contains no pseudoreflection since $n\ge2$. Its nontrivial element has age $n/2$, so Theorem~\ref{thm:ReidTai} gives the first statement. Since $\det(-\Id_n)=(-1)^n$, Theorem~\ref{thm:Watanabe} shows that $S:=\C[x_1,\dots,x_n]^{\pm1}$ is Gorenstein if and only if $n$ is even. Now $Q_n=\Spec S$ is canonical, hence Cohen--Macaulay (Section~\ref{sec:conventions}), so $S$ is Gorenstein if and only if $K_{Q_n}$ is Cartier. If $n$ is odd, the form $\omega:=dx_1\wedge\dots\wedge dx_n$ changes sign under $-\Id_n$, while $\omega^{\otimes2}$ is invariant. Hence $\omega^{\otimes2}$ gives a generator of $\OO_{Q_n}(2K_{Q_n})$, and $2K_{Q_n}$ is Cartier.

Finally, $S$ is the ring of polynomials involving only monomials of even degree, and the maximal ideal of $0$ is $\fm=\bigoplus_{j\ge1}S_{2j}$, so that $\fm/\fm^2\cong S_2$ has dimension $n(n+1)/2$. Since $\dim Q_n=n<n(n+1)/2$ for $n\ge2$, the local ring $\OO_{Q_n,0}$ is not regular.
\end{proof}

\section{The examples: proof of Proposition~\ref{prop:examples} and Corollary~\ref{cor:allN}}\label{sec:examples}

In this section we construct the examples of Proposition~\ref{prop:examples} and we prove all its statements, except for the description of the fibers over the singular points of the base in part (d), which is proved in Section~\ref{sec:fibers}.

Let $n\ge3$ and put $d:=n-1\ge2$. Let $B=(\P^1)^d$ with coordinates $([a_{1,0}:a_{1,1}],\dots,[a_{d,0}:a_{d,1}])$, and let $\iota\colon B\to B$ be the involution
\[
\iota\colon([a_{1,0}:a_{1,1}],\dots,[a_{d,0}:a_{d,1}])\longmapsto([-a_{1,0}:a_{1,1}],\dots,[-a_{d,0}:a_{d,1}]).
\]
Let $\tX:=B\times\P^1=(\P^1)^n$, with coordinates $[x:y]$ on the last factor, and let $G=\Z/2\Z$ act on $\tX$ by
\[
(b,[x:y])\longmapsto(\iota(b),[-x:y]).
\]
Set $X:=\tX/G$ and $Y:=B/G$, and let $\pi\colon\tX\to X$ and $\varrho\colon B\to Y$ be the quotient maps. The projection $\tp\colon\tX\to B$ is $G$-equivariant, so it descends to a morphism $p\colon X\to Y$, and we have the commutative diagram
\[
\begin{CD}
\tX @>{\pi}>> X\\
@V{\tp}VV @VV{p}V\\
B @>{\varrho}>> Y
\end{CD}
\]

\medskip
\noindent\textbf{Local structure.} Each factor $\P^1$ is covered by the two affine lines $\{a_1\ne0\}$ and $\{a_0\ne0\}$, with coordinates $u=a_0/a_1$ and $\bar u=a_1/a_0$ respectively, and the map $[a_0:a_1]\mapsto[-a_0:a_1]$ acts on them by $u\mapsto-u$, respectively $\bar u\mapsto-\bar u$. Hence it has exactly two fixed points, $[0:1]$ and $[1:0]$. Taking products of charts, we obtain the following, where $u_i$ denotes the coordinate on the $i$-th factor of $B$ centered at the fixed point, and $t$ the analogous coordinate on the last factor:
\begin{enumerate}
\item [(i)] $\iota$ has exactly $2^d$ fixed points on $B$, and each of them has an $\iota$-stable open neighborhood $V_B\cong\A^d$ on which $\iota$ acts as $-\Id_d$ in the coordinates $(u_1,\dots,u_d)$;
\item [(ii)] $G$ has exactly $2^{d+1}=2^n$ fixed points on $\tX$, namely the points $(s,[0:1])$ and $(s,[1:0])$ with $s$ a fixed point of $\iota$, and each of them has a $G$-stable open neighborhood $V\cong\A^n$, with coordinates $(u_1,\dots,u_d,t)$, on which $G$ acts as $-\Id_n$.
\end{enumerate}

\begin{proof}[Proof of Proposition~\ref{prop:examples}, except for the description of the fibers in \textup{(d)}]
Let $p\colon X\to Y$ be the morphism constructed above, and keep the same notation. We proceed in four steps. We observe that projectivity and normality of $X$ and $Y$ follow because these varieties are quotients of normal projective varieties by finite groups.

\smallskip
\noindent\emph{Step 1: we prove \textup{(a)} and \textup{(b)}.} The quotient maps $\pi$ and $\varrho$ are \'etale outside the fixed points (Lemma~\ref{lem:etale}) and $\tX$ and $B$ are smooth, so $X$ and $Y$ are smooth outside the $2^n$ and $2^d$ images of the fixed points. By the above description of the local structure, each fixed point has a neighborhood $V$ whose images $\pi(V)=V/G\subset X$ and $\varrho(V_B)=V_B/G\subset Y$ are open subsets isomorphic to $Q_n$ and to $Q_d$ respectively, the fixed point corresponding to $0$. We now apply Lemma~\ref{lem:Qn} to $Q_n$ with $n\ge3$ and to $Q_{n-1}$ with $n-1\ge2$, noticing that $Q_2=\C^2/\{\pm1\}$ is the $A_1$ singularity, and we get \textup{(a)} and \textup{(b)}. In particular $X$ is terminal and $Y$ is singular.

\smallskip
\noindent\emph{Step 2: $\Q$-factoriality and non-factoriality of $X$, i.e.\ part \textup{(c)}.} The varieties $X$ and $Y$ are $\Q$-factorial by \cite[5.15]{KM}.

It remains to see that $X$ is not factorial. Let $\tilde x=(\xi_1,\dots,\xi_n)\in\tX$ be a fixed point of $G$, and let $x:=\pi(\tilde x)$. Let $V\cong\A^n$ be the $G$-stable chart around $\tilde x$ with coordinates $(u_1,\dots,u_d,t)$ as above. Since $G$ acts on $V$ as $-\Id_n$, the generator $g$ of $G$ satisfies $g\cdot u_1=-u_1$, where $g\cdot\varphi:=\varphi\circ g$ denotes the action of $g$ on functions. Consider $\tilde D:=\{\xi_1\}\times(\P^1)^{n-1}\subset\tX$. It is a $G$-invariant prime divisor, and $\tilde D\cap V=\{u_1=0\}$. Let $D:=\pi(\tilde D)$. Since $\tilde D$ is $G$-invariant, $\pi^{-1}(D)=\tilde D$; moreover $\pi$ is \'etale at the generic point of $\tilde D$ by Lemma~\ref{lem:etale}. Thus $\pi^*D=\tilde D$.

Suppose that $D$ is Cartier at $x$, and let $h$ be a local equation of $D$ at $x$. Then $f:=h\circ\pi$ is a local equation of $\tilde D$ at $\tilde x$; moreover $g\cdot f=f$, because $\pi\circ g=\pi$. Therefore $f=\varepsilon u_1$ with $\varepsilon\in\OO_{\tX,\tilde x}^*$. Applying $g$ we get $f=g\cdot f=(g\cdot\varepsilon)(g\cdot u_1)=-(g\cdot\varepsilon)\,u_1$, hence $g\cdot\varepsilon=-\varepsilon$. Evaluating at $\tilde x$ gives $\varepsilon(\tilde x)=-\varepsilon(\tilde x)$, so $\varepsilon(\tilde x)=0$, and we get a contradiction.
\smallskip

\noindent\emph{Step 3: $X$ is a Fano variety, and $p$ is an elementary contraction with one-dimensional fibers.} By Lemma~\ref{lem:etale} we know that $\pi$ is \'etale outside a closed subset of codimension $\ge2$, hence $K_{\tX}=\pi^*K_X$ as Weil divisors. Since $\pi$ is finite and surjective and $\pi^*(-K_X)=\OO(2,\dots,2)$ is ample, $-K_X$ is ample, that is, $X$ is a Fano variety; in particular $p$ is $K_X$-negative.

Next, $p$ is a contraction with one-dimensional fibers. Indeed $p$ is surjective, because $p\circ\pi=\varrho\circ\tp$ is. For $b\in B$ put $\ell_b:=\{b\}\times\P^1$. The points of $B$ over $\varrho(b)$ are $b$ and $\iota(b)$, and $g(\ell_b)=\ell_{\iota(b)}$, so that $p^{-1}(\varrho(b))=\pi(\ell_b)$. Hence every fiber of $p$ is connected and one-dimensional.
It remains to compute the Picard numbers $\rho_{X}$ and $\rho_Y$. The pullback $\pi^*\colon N^1(X)_\Q\to N^1(\tX)_\Q$ is injective, because $\pi$ is surjective. It is also surjective. Indeed, $N^1(\tX)_\Q$ is generated by the classes of the $n$ divisors $\tilde D_i\subset\tX$ of the points whose $i$-th coordinate is $[0:1]$. Each $\tilde D_i$ is $G$-invariant, so $\pi^*\pi(\tilde D_i)=\tilde D_i$ as in Step~2, and $\pi(\tilde D_i)$ is $\Q$-Cartier because $X$ is $\Q$-factorial. Hence $\rho_X=\rho_{\tX}=n$. The same argument applies to $\varrho\colon B\to Y$ and gives $\rho_Y=n-1$. Therefore $p$ is elementary.

\smallskip
\noindent\emph{Step 4: $p$ is not flat.} Let $s_0\in B$ be a fixed point of $\iota$, let $y_0=\varrho(s_0)$ be its image, and let $\tilde q=(s_0,[1:1])\in\tX$. In the coordinate $t=x/y$, $G$ sends $t=1$ to $t=-1$, so $\tilde q$ has trivial stabilizer and $\pi$ is \'etale at $\tilde q$ (Lemma~\ref{lem:etale}). Since $\tX$ is smooth, the point $q:=\pi(\tilde q)$ is a smooth point of $X$. Moreover $p(q)=y_0$. Since $y_0$ is a singular point of $Y$ by Step~1, $p$ is not flat at $q$ \cite[Theorem~23.7]{Matsumura}. More precisely, $X$ is terminal, hence klt, so $p$ is a conic fibration by Step~3; as $X$ has isolated singularities, Corollary~\ref{cor:nonflat} gives $W=\Sing(Y)$, that is, $p$ is flat exactly over $Y_\reg$. This proves the first assertion of (d).
\end{proof}

\begin{remark}\label{rem:toroidal}
For $n=3$, the preimage under $p$ of the open set $V_B/G\cong Q_2=\C^2/\{\pm1\}\subset Y$ is $(\C^2\times\P^1)/G$, i.e.\ over a neighborhood of a singular point of $Y$ the contraction is the quotient of $\P^1\times\C^2$ by $(x;u,v)\mapsto(-x;-u,-v)$. This is the toroidal $\Q$-conic bundle of \cite[(1.1.1)]{MP} with $m=2$ and $a=b=1$ in their notation.
\end{remark}

\begin{proof}[Proof of Corollary~\ref{cor:allN}]
Denote by $p_4\colon X_4\to Y_4$ the contraction constructed in the proof of Proposition~\ref{prop:examples} for $n=4$. We take $\tX_4=(\P^1)^4$, put $\ell:=N-4$, and let
\[
X_N:=X_4\times(\P^1)^\ell,\qquad Y_N:=Y_4\times(\P^1)^\ell,\qquad p_N:=p_4\times\Id.
\]
Since $G$ acts trivially on the factor $(\P^1)^\ell$, we have $X_N=(\tX_4\times(\P^1)^\ell)/G$ and $Y_N=(B\times(\P^1)^\ell)/G$, where now $\tX_4\times(\P^1)^\ell=(\P^1)^N$ and $B\times(\P^1)^\ell=(\P^1)^{N-1}$. The fixed loci of $G$ are the products of the fixed points of Section~\ref{sec:examples} with $(\P^1)^\ell$, of codimension $4$ and $3$ respectively. The varieties $X_N$ and $Y_N$ are projective, normal and $\Q$-factorial by \cite[5.15]{KM}, and, these fixed loci having codimension $\ge2$, $(\P^1)^N\to X_N$ is quasi-\'etale (Lemma~\ref{lem:etale}). Moreover $X_N$ is terminal and Gorenstein, because $X_4$ is so by Proposition~\ref{prop:examples} and $(\P^1)^\ell$ is smooth.

Exactly as in Step~3 of the proof of Proposition~\ref{prop:examples}, we deduce that $-K_{X_N}$ is ample. Moreover, the fibers of $p_N$ are those of $p_4$, hence by the same step, it follows that they are connected and one-dimensional. It also follows that $G$ preserves each factor, so $\rho_{X_N}=N$ and $\rho_{Y_N}=N-1$, i.e.\ $\rho_{X_N}-\rho_{Y_N}=1$. Thus $p_N$ is an elementary $K_{X_N}$-negative contraction.

Finally, the point $\tilde q=(s_0,[1:1],w)$, with $s_0$ a fixed point of $\iota$ and $w\in(\P^1)^\ell$ arbitrary, has trivial stabilizer, so $\pi$ is \'etale at $\tilde q$ (Lemma~\ref{lem:etale}) and, since $(\P^1)^N$ is smooth, its image $q\in X_N$ is a smooth point. Its image in $Y_N$ is a singular point, because $Y_N=Y_4\times(\P^1)^\ell$ and $\varrho(s_0)$ is a singular point of $Y_4$. Hence $p_N$ is not flat at $q$ \cite[Theorem~23.7]{Matsumura}.
\end{proof}

\section{The fibers over the singular points of the base}\label{sec:fibers}

The following result completes the proof of Proposition~\ref{prop:examples}(d).

\begin{proposition}\label{prop:fiber}
Let $p\colon X\to Y$ be the contraction constructed in Section~\ref{sec:examples}, let $s_0\in B$ be a fixed point of the involution $\iota$, and let $y_0:=\varrho(s_0)\in Y$. Then $(Z_{y_0})_\red=C:=\pi(\{s_0\}\times\P^1)$ is an irreducible curve with $-K_X\cdot C=1$, $[Z_{y_0}]=n\,[C]$, and $Z_{y_0}$ is Cohen--Macaulay. In particular
\[
-K_X\cdot[Z_{y_0}]=n,
\]
the fiber $Z_{y_0}$ is not reduced, and the conditions \textup{(H1)} and \textup{(H2)} both fail over $y_0$.
\end{proposition}

\begin{proof}
Put $d=n-1$ and $\tilde C:=\{s_0\}\times\P^1\subset\tX$.

\smallskip
\noindent\emph{The reduced fiber.} Since $s_0$ is the only point of $B$ over $y_0$, and $\iota(s_0)=s_0$, we have $p^{-1}(y_0)=\pi(\tilde C)$ as sets (see Step~3 in the proof of Proposition~\ref{prop:examples}); hence $(Z_{y_0})_\red=C$. The group $G$ acts on $\tilde C$ by $t\mapsto-t$, so $\pi|_{\tilde C}\colon\tilde C\to C$ has degree $2$.

\smallskip
\noindent\emph{The degree of $-K_X$ on $C$.} We have $K_{\tX}=\OO(-2,\dots,-2)$, whose restriction to $\tilde C=\{s_0\}\times\P^1$ has degree $-2$. Since $K_{\tX}=\pi^*K_X$, the projection formula gives
\[
-2=\deg\bigl(\pi^*K_X|_{\tilde C}\bigr)=\deg(\pi|_{\tilde C})\,(K_X\cdot C)=2\,(K_X\cdot C),
\]
hence $-K_X\cdot C=1$. If $n$ is odd, we apply the same computation to the Cartier divisor $2K_X$ and divide by $2$.

\smallskip
\noindent\emph{The multiplicity of the fiber.} Let $V_B=\Spec A$, $A=\C[u_1,\dots,u_d]$, be the $\iota$-stable chart around $s_0$ of Section~\ref{sec:examples}, on which $\iota$ acts by $u_i\mapsto-u_i$. Then $V_B/\iota=\Spec R$, with $R:=A^\iota$ the ring of even polynomials, is an open neighborhood of $y_0$ in $Y$, and $y_0$ corresponds to the maximal ideal $\fm_R$ of $R$ at the origin. Every even polynomial without constant term is a combination of products of some $u_iu_j$ with even polynomials, so $\fm_R$ is generated by the quadratic monomials $u_iu_j$, and therefore
\[
\fm_RA=\fm_A^2,\qquad\fm_A=(u_1,\dots,u_d).
\]
Let $\P^1_\circ:=\P^1\setminus\{[0:1],[1:0]\}$ be the locus $t\ne0,\infty$ in the last factor. The group $G$ acts freely on $\A^d\times\P^1_\circ$ (as $t\mapsto-t$ has no fixed point there), so the quotient map $\varepsilon\colon\A^d\times\P^1_\circ\to(\A^d\times\P^1_\circ)/G\subset X$ is \'etale (Lemma~\ref{lem:etale}), and its image is an open subset of $X$ containing the generic point $\eta_C$ of $C$. Since $p\circ\varepsilon=\varrho\circ\tp$, the scheme-theoretic preimage of $Z_{y_0}$ under $\varepsilon$ is
\[
\varepsilon^{-1}(Z_{y_0})=\Spec(A/\fm_RA)\times\P^1_\circ=\Spec(A/\fm_A^2)\times\P^1_\circ,
\]
whose only irreducible component is $\{0\}\times\P^1_\circ$, with generic point $\tilde\eta$ mapping to $\eta_C$. As $\varepsilon$ is \'etale, $\OO_{X,\eta_C}\to\OO_{\tX,\tilde\eta}$ is a flat local homomorphism such that the maximal ideal of the source generates the maximal ideal of the target; hence it preserves the length of modules of finite length. Applying this to $\OO_{Z_{y_0},\eta_C}$, we get
\[
\operatorname{length}\OO_{Z_{y_0},\eta_C}=\operatorname{length}\OO_{\varepsilon^{-1}(Z_{y_0}),\tilde\eta}=\dim_\C A/\fm_A^2=d+1=n,
\]
the vector space $A/\fm_A^2$ having basis $1,u_1,\dots,u_d$. Thus $Z_{y_0}$ is generically non-reduced along $C$, with $[Z_{y_0}]=n[C]$, and $-K_X\cdot[Z_{y_0}]=n(-K_X\cdot C)=n$.

\smallskip
Finally, $Z_{y_0}$ is Cohen--Macaulay by Lemma~\ref{lem:fibers}(iii). Since $n\ge3$, we have $-K_X\cdot[Z_{y_0}]\ne2$, so \textup{(H1)} fails; and $Z_{y_0}\ne(Z_{y_0})_\red$, so \textup{(H2)} fails as well.
\end{proof}

\begin{remark}\label{rem:second-proof}
The general fiber $F$ of $p$ satisfies $-K_X\cdot F=2$ by Remark~\ref{rem:general-fiber}. This gives a second proof that $p$ is not flat over $y_0$: if $p$ were flat over a connected neighborhood of $y_0$, then $-K_X\cdot[Z_{y_0}]=2$ by Lemma~\ref{lem:degconst}, whereas $-K_X\cdot[Z_{y_0}]=n$. Theorem~\ref{thm:main} applies to $p$ for every $n\ge3$, while Corollary~\ref{cor:conics} applies only for $n$ even, when $X$ is Gorenstein: then every fiber of $p$ over $Y_\reg$ is a plane conic.
\end{remark}

\begin{remark}\label{rem:HJL} In dimension $3$, if $X$ is not assumed to be Gorenstein, the base of a $\Q$-conic bundle can be singular, but it has only Du Val singularities of type $A$ \cite[Theorem~1.2.7]{MP}. If $X$ is Gorenstein but only canonical, the base can have worse singularities: by a theorem of Han, Jiang and Luo, conjectured by Shokurov, it is $\frac12$-lc as soon as $K_Y$ is $\Q$-Cartier \cite[Theorem~1.4]{HJL}. We recall the example of Han, Jiang and Luo (\cite[Example~1.3]{HJL} with $m=1$; compare \cite[Example~10.6.1]{Pro18}) to deduce that, at least locally, the flatness statement of Theorem~\ref{thm:Cutkosky} fails for Gorenstein canonical threefolds. Let $\mu_4=\langle i\rangle$ act on $\P^1_x\times\C^2_{u,v}$ by $(x;u,v)\mapsto(-x;iu,iv)$, and let $p'\colon X':=(\P^1\times\C^2)/\mu_4\to Y':=\C^2/\mu_4$ be the induced morphism. The variety $X'$ is $\Q$-factorial by \cite[5.15]{KM}, Gorenstein and canonical. Moreover, the singular locus of $X'$ is the fiber over the origin $o\in Y'$, and $Y'$ has a singularity of type $\frac14(1,1)$ at $o$. We point out that $p'$ is not flat. Indeed $X'$ is Gorenstein, while $Y'$ is not Gorenstein at $o$ by Theorem~\ref{thm:Watanabe}(2): the generator of $\mu_4$ acts on $\C^2$ as $\mathrm{diag}(i,i)$, which has determinant $-1$, and $\mu_4$ contains no pseudoreflection. Since the Gorenstein property descends along flat local homomorphisms \cite[Theorem~23.4]{Matsumura}, $p'$ is not flat at any point of the fiber over $o$.
\end{remark}

\subsection{The factorial case}\label{sec:questions}

The results above leave open the case of factorial varieties.

For even $n\ge4$ the varieties $X$ of Proposition~\ref{prop:examples} and $X_N$ of Corollary~\ref{cor:allN} are Gorenstein, terminal and $\Q$-factorial \cite[5.15]{KM}, so they satisfy all hypotheses of Theorem~\ref{thm:Cutkosky} but the dimension. They are not factorial: for $X$ this is Proposition~\ref{prop:examples}(c). For $X_N=X_4\times(\P^1)^\ell$, notice that if $D\subset X_4$ is a Weil divisor which is not Cartier at $x$, then $D\times(\P^1)^\ell$ is not Cartier at $(x,w)$, because a local equation of it would restrict to a local equation of $D$ on the slice $X_4\times\{w\}$. This is forced by the base, which is not factorial either, in view of the following lemma. The same conclusion is proved in \cite[Lemma~2.21]{Casagrande} for special contractions of fiber type \cite[Definition~2.3]{Casagrande}.

\begin{lemma}\label{lem:factorial-base}
Let $X$ be a projective variety with klt singularities, and let $p\colon X\to Y$ be an elementary $K_X$-negative contraction of fiber type. If $X$ is factorial, then so is $Y$.
\end{lemma}

\begin{proof}
We follow the argument of \cite[Lemma~3.3]{RomanoNonEl}. Let $D\subset Y$ be a prime Weil divisor, let $U:=Y_\reg$, and let $\tilde D$ be the closure in $X$ of the Cartier divisor $p^*(D|_U)$ on $p^{-1}(U)$. Since $X$ is factorial, $\tilde D$ is Cartier. As $\rho_X-\rho_Y=1$, the curves contracted by $p$ are all numerically proportional to a curve contained in a fiber over a point of $U$, so $\tilde D\cdot C=0$ for every curve $C$ contracted by $p$. Since $p$ is the contraction of a $K_X$-negative extremal ray, \cite[Theorem~3.7(4)]{KM} gives $\OO_X(\tilde D)\cong p^*L$ for a line bundle $L$ on $Y$, and hence $\tilde D=p^*D'$ for an effective Cartier divisor $D'$ on $Y$, because $p_*\OO_X=\OO_Y$. Now $D'$ and $D$ coincide on $U$, and $Y\setminus U$ has codimension $\ge2$; thus $D$ is the Weil divisor associated with $D'$, so $D$ is Cartier.
\end{proof}

The argument of Step~2 in the proof of Proposition~\ref{prop:examples}, applied to $B$ and $\iota$, shows that the base $Y$ of Proposition~\ref{prop:examples} is not factorial at its singular points; hence Lemma~\ref{lem:factorial-base} gives another proof that $X$ is not factorial. In dimension $3$, instead, the two notions coincide for Gorenstein terminal varieties (see Section~\ref{sec:intro}). Since our examples are not factorial, they do not rule out a factorial version of Cutkosky's theorem in higher dimension; by Lemma~\ref{lem:factorial-base} and Theorem~\ref{thm:main}(a), the base of a counterexample to the following question would be factorial and singular.
\begin{question}\label{q:factorial}
Let $p\colon X\to Y$ be an elementary $K_X$-negative contraction of fiber type with one-dimensional fibers from a projective Gorenstein terminal \emph{factorial} variety of dimension $\ge4$. Is $p$ flat?
\end{question}

By Theorem~\ref{thm:main}(b), Question~\ref{q:factorial} asks whether every fiber of $p$ has anticanonical degree $2$.

\subsection*{Acknowledgments}
The author is grateful to Jaros\l aw Wi\'sniewski for helpful discussions, for drawing her attention to the question of flatness, and for the references \cite{AWview, KollarFlat}. She also thanks Pedro Montero for pointing out the toroidal example in dimension three. The author acknowledges support from the GNSAGA project: ``Conic bundle structures and vector bundles in the birational geometry of Fano varieties'' (CUP E53C25002010001). She is also supported by the MIUR Excellence Department Project awarded to Dipartimento di Matematica, Università di Genova, CUP D33C23001110001.
\subsection*{Use of AI tools}
Claude (Anthropic) was used at the final stage as a reader of the manuscript and for \LaTeX{} editing. Its feedback led the author to the classical results of Grothendieck on flatness: an earlier version proved flatness under the joint conditions \textup{(H1)} and \textup{(H2)}, whereas the result is now attributed to Grothendieck and stated under \textup{(H2)} alone (Proposition~\ref{prop:reduced-flat}).


\end{document}